\documentclass{amsart}
\usepackage{mathrsfs}
\usepackage{amsfonts}
\usepackage{amsmath}
\usepackage{amssymb}
\usepackage{amsthm}
\usepackage{enumerate}
\usepackage{color}
\usepackage{tikz}

\usepackage[pdftex,linkcolor=blue,citecolor=blue,backref=page]{hyperref}

\numberwithin{equation}{section}

\allowdisplaybreaks
\theoremstyle{definition}
\newtheorem{theorem}{Theorem}[section]

\newtheorem{lemma}[theorem]{Lemma}
\newtheorem{corollary}[theorem]{Corollary}

\newtheorem{proposition}[theorem]{Proposition}

\newcommand{\GK}{\operatorname{GKdim}}

\newcommand{\LDT}{\text{LDT}}

\newcommand{\dd}{\operatorname{d}}

\newcommand{\NN}{\mathbb{N}}
\newcommand{\RR}{\mathbb{R}}

\newcommand{\FF}{\mathbb{F}}

\newcommand{\gsb}{Gr\"obner-Shirshov basis}

\newcommand{\lc}{\operatorname{lc}}

\title{Gelfand-Kirillov dimension of Novikov algebras}

\author[Li]{Yu Li}
\address{School of Mathematics and Statistics,
Huizhou University, Huizhou, Guangdong 516007, China}
\email{liyu820615@126.com}

\author[Wang]{Yanhua Wang}
\address{School of Mathematics, Shanghai Key Laboratory of Financial Information Technology, Shanghai University of Finance and Economics, Shanghai 200433, China}
\email{yhw@mail.shufe.edu.cn}

\author[Xu]{Yongjun Xu}
\address{School of Mathematical Sciences, Qufu Normal University,
Qufu 273165, China}
\email{yjxu2002@163.com}

\author[Zhang]{James J. Zhang}
\address{Department of Mathematics, Box 354350,
University of Washington, Seattle, Washington 98195, USA}
\email{zhang@math.washington.edu}

\author[Zhang]{Zerui Zhang}
\address{School of Mathematical Sciences,
South China Normal University,
Guangzhou 510631, China}
\email{zeruizhang@scnu.edu.cn}

\author[Zhao]{Xiangui Zhao$^*$}
\address{School of Mathematics and Statistics,
Huizhou University, Huizhou, Guangdong 516007, China}
\email{zhaoxg@hzu.edu.cn}
\date{\today}

\thanks{$^*$ Corresponding author}

\subjclass[2020]{16P90, 17A30.}

\keywords{Novikov algebra, Gelfand-Kirillov dimension}

\begin{document}

\begin{abstract}
We study the Gelfand-Kirillov dimension (GK-dimension) of Novikov algebras. A central problem is to determine which values can occur as the GK-dimension of finitely generated Novikov algebras. We first show that for every real number $r \in (0,1)$, there exists a one-generated non-associative algebra of GK-dimension $r$. For the class of Novikov algebras, however, we prove that no finitely generated Novikov algebra has GK-dimension strictly between $0$ and $1$.
The main difficulty then lies in constructing Novikov algebras of GK-dimension at least one: for any given real number $q \in [1,\infty)$ or $q=\infty$, we explicitly construct a one-generated Novikov algebra of GK-dimension $q$. Consequently, the set of possible values of the GK-dimension of finitely generated Novikov algebras is $\{0\} \cup [1,\infty) \cup \{\infty\}$.
\end{abstract}

\maketitle


\setcounter{section}{-1}

\section{Introduction}
\label{xxsec0}
Throughout this article let $\FF$ be a base field.
All algebraic objects in this article are over $\FF$ unless otherwise stated.

Novikov algebras were introduced independently by Gelfand and Dorfman \cite{GD79} in the study of Hamiltonian operators,
and by Balinskii and Novikov \cite{BN85} in the investigation of linear Poisson brackets of hydrodynamic type.
A (right) Novikov algebra $A$ is a non-associative algebra over $\FF$ equipped with a bilinear product satisfying the two identities
 $$
  (xy)z-x(yz)=(xz)y-x(zy)
  $$
  and
  $$
    x(yz)=y(xz)
 $$
 for all $x,y,z\in A$.
The first identity says that the associator is symmetric in the last two arguments, i.e.,
 the algebra is right-symmetric,
while the second identity is left commutativity.
The commutator $[x,y]=xy-yx$ then endows a Novikov algebra with a Lie algebra structure.
A fundamental source of examples is the Gelfand-Dorfman construction:
every commutative associative algebra $(C, \cdot)$ with a derivation $D$ becomes a (right) Novikov algebra
under the product $a \circ b := D(a) \cdot b$.

Novikov algebras have been extensively studied.
Regarding the classification of simple Novikov algebras,
Zelmanov \cite{Zelmanov} proved that every finite-dimensional simple Novikov algebra  over an algebraically closed field of characteristic zero is one-dimensional;
 Osborn \cite{Osborn1,Osborn2}
 classified finite-dimensional simple Novikov algebras with an idempotent element over fields of characteristic $p>2$
and studied infinite-dimensional simple Novikov algebras of
characteristic zero in \cite{Osborn3};
and Xu \cite{Xu96,Xu01} studied finite-dimensional simple Novikov algebras over a field of characteristic $p>2$ and infinite-dimensional simple Novikov algebras over a field of characteristic zero (see \cite{Xu01}  for corrections to \cite{Osborn3}).

The structure theory of Novikov algebras has also been studied intensively,
see, e.g., Xu \cite{Xu95, Xu96, Xu97, Xu00},
Bai and Meng  \cite{Bai1,Bai3},
Chen, Niu and Meng \cite {CNM08},
and Burde and Dekimpe \cite{BD06}.
The combinatorial theory of Novikov algebras has been investigated by
Dzhumadil'daev and L\"{o}fwall \cite{DL02} (free Novikov algebras),
 Makar-Limanov and Umirbaev \cite {Freedom} (Freiheitssatz),
 Bokut, Chen and Zhang \cite{BCZ17,BCZ18} (\gsb\ theory and embeddings),
Shestakov and Zhang \cite{SZ20} (solvability and nilpotency),
Ferreira dos Santos, Kuz'min, and Lopatin \cite{FKL25} (polynomial identities),
Dotsenko, Ismailov and Umirbaev \cite{DIU26}
(polynomial identities),
Pozhidaev and
 Zhelyabin \cite{PZ26} (simple and semisimple finite-dimensional Novikov algebras).

Let $A$ be an algebra (not necessarily associative)
generated by a finite set $X$.  Let $\NN$ be the set of natural numbers, and $\NN^*$ the set of positive integers.
Denote by $A_n(X)$ the subspace of $A$ spanned by all (non-associative) monomials in $X$ of length not exceeding $n\in\NN$.
The Gelfand-Kirillov dimension
(GK-dimension for short) of the algebra $A$
is defined to be
\[
\GK(A):= \limsup_{n\to\infty} \;
\log_n \left[\dim_{\FF}(A_n(X))\right].
\]

It is well known that the range of possible values for the GK-dimension of an associative algebra is
\begin{equation*}
R_{\GK}:=\{0\}\cup\{1\}\cup[2,\infty) \cup \{\infty\}.
\end{equation*}
For associative algebras, the gap between $0$ and $1$ follows easily from the definition of GK-dimension
(for non-associative algebras this gap does not exist; see Theorem \ref{prop-GK01}). The existence of associative algebras
$A$ with $1 < \GK(A) < 2$ was an open problem for some years until Bergman (see \cite[Theorem 2.5]{KL00})
proved that no such algebra exists.
Bergman's gap theorem is also
valid for some other classes of algebras, for example, Jordan algebras
\cite{MZ96}, dialgebras \cite{zhang2019no} and nonsymmetric operads \cite{QXZZ20}.
However, there exist
Lie algebras \cite{Pet97}, Jordan superalgebras \cite{PS19}, brace algebras \cite{LMZZ25}, and shuffle operads \cite{LQXZZZ26-2}  with
GK-dimension strictly between $1$ and $2$.
By a theorem of Borho and Kraft \cite{BK76}
(see also \cite{War84}),
for any $q \in [2,\infty)$ there exists a two-generated associative algebra $A$ with $\GK(A)=q$. We
refer to \cite{KL00} for more background on the GK-dimension of associative algebras.

In the present article,
we study the GK-dimension of Novikov algebras.
We show that the set of possible values of the GK-dimension
of finitely generated Novikov algebras is $\{0\}\cup [1,\infty)\cup \{\infty\}$.
More precisely, there is no finitely generated
Novikov algebra whose GK-dimension lies strictly between $0$ and $1$ (Theorem \ref{thm-gap01}); for every $q \in [1,\infty)$
there exists a one-generated Novikov algebra with GK-dimension $q$ (Theorem \ref{thm-02}), in particular, Bergman's gap theorem fails for Novikov
algebras;
and the value
$\infty$ is also attained (e.g. by the free Novikov algebra on one generator; see Corollary \ref{GK=infty}).

The rest of this paper is organized as follows.
In Section \ref{sec_GK<1},
we prove that for each real number $r\in(0,1)$,
there exists a one-generated non-associative algebra of GK-dimension $r$ and
that there is no finitely generated Novikov algebra whose GK-dimension lies strictly between $0$ and $1$.
In Section \ref{sec_GK-int}, we study the free Novikov algebra on one generator, which has GK-dimension
$\infty$, and for an arbitrary positive integer $m$, we construct a one-generated Novikov algebra with GK-dimension $m$.
In Section \ref{sec_GK-nonInt},
we construct,
for an arbitrary real number $r>1$,
a one-generated Novikov algebra with GK-dimension $r$.

\section{Algebras of GK-dimension less than one}
\label{sec_GK<1}
In this section, we prove that for each real number $r\in(0,1)$,
there exists a one-generated non-associative algebra of GK-dimension  $r$. We also show that there is no finitely generated Novikov algebra
whose GK-dimension lies strictly between $0$ and $1$.

Given a real number $r$, let $\lfloor r\rfloor$ and $\lceil r\rceil$
denote the greatest integer less than or equal to $r$ and the least integer greater than or equal to $r$, respectively.

Fix a real number $r\in(0,1)$.
We define recursively a set of non-associative words in $x$.
Let $x^{(0)}=x$ and $x^{(j+1)}=(x^{(j)}x^{(j)})$ for all $j\in\NN$.
Denote
$b_{0,j}=x^{(j)}$
and $b_{i+1,j}=(xb_{i,j})$ for all $i,j\in\NN$.
Let
$$
B=\{b_{i,j}\mid 0\leq i\leq \lfloor 2^{j\cdot r}\rfloor-1, j\in \NN\}.
$$
Let $A_r$ be the vector space with basis $B$.
Define a bilinear multiplication on $A_r$ as follows:
for $u,v\in B$,
$$
u\circ v=
\begin{cases}
  (uv), & \mbox{if } (uv)\in B; \\
  0, & \mbox{otherwise}.
\end{cases}
$$
Then $(A_r,\circ)$ is a non-associative algebra generated by~$x$.
\begin{theorem}
 \label{prop-GK01}
 The GK-dimension of the algebra $A_r=(A_r,\circ)$ is $r$.
\end{theorem}

\begin{proof}
Let $f(n)$ denote the number of non-associative words in $B$ of degree $\le n$.
For each $n$, there exists a unique $j$ such that $2^j\le n<2^{j+1}$ (equivalently $j\le \log_2 n <j+1$).
Then by the construction of $B$, we have
\begin{align*}
f(n)&\ge\lfloor 2^{0\cdot r}\rfloor+\lfloor 2^{1\cdot r}\rfloor+\dots+\lfloor 2^{(j-1) \cdot r }\rfloor\\
&\ge  2^{0\cdot r}+ 2^{1\cdot r}+\dots+ 2^{(j-1) \cdot r}-j\\
&=\frac{1-(2^r)^{j}}{1-2^r}-j\\
&\ge \frac{(2^r)^{\log_2 n-1}-1}{2^r-1}-\log_2 n\ \ \ \ \ (\text{since } j\le \log_2 n <j+1)\\
&= \frac{n^r}{(2^r-1)2^r}-\frac{1}{2^r-1}-\log_2 n
\end{align*}
and
\begin{align*}
f(n)&\le\lfloor 2^{0\cdot r}\rfloor+\lfloor 2^{1\cdot r}\rfloor+\dots+\lfloor 2^{j \cdot r}\rfloor\\
&\le  2^{0\cdot r}+ 2^{1\cdot r}+\dots+ 2^{j \cdot r}\\
&=\frac{1-(2^r)^{j+1}}{1-2^r}\\
&\le \frac{(2^r)^{\log_2 n+1}-1}{2^r-1}\ \ \ \ \ (\text{since } j\le \log_2 n )\\
&= \frac{2^r\cdot n^r}{2^r-1}-\frac{1}{2^r-1}.
\end{align*}

We conclude that for all $n$,
$$
\frac{n^r}{(2^r-1)2^r}-\frac{1}{2^r-1}-\log_2 n<f(n)\le \frac{2^r\cdot n^r}{2^r-1}-\frac{1}{2^r-1}.
$$

Recall from \cite[p. 5]{KL00} that,
given two (eventually) monotone increasing functions $f$ and $g$ from $\NN$ to $\RR^+$,
we set $f\leq^* g$ if there exist $c,m\in\NN$ such that
$f(n)\leq cg(mn)$ for $n\gg0$,
and $f\sim g$ if $f\leq^*g$ and $g\leq^*f$.

As a result $f(n)\sim n^r$ and hence $\GK(A_r)=r$.
\end{proof}

To the best of our knowledge,
this is the first example of an algebra with GK-dimension strictly between $0$ and $1$.

In the remainder of this section, we study finitely generated Novikov algebras of GK-dimension $<1$.

\begin{theorem}
\label{thm-gap01}
There is no finitely generated Novikov algebra whose GK-dimension lies strictly between $0$ and $1$.
\end{theorem}
\begin{proof}
Let $A$ be a finitely generated Novikov algebra generated by a finite set $X$.
Suppose $\GK(A)<1$.
It suffices to show that $\dim(A)<\infty$ (and thus $\GK(A)=0$).

For $a\in A$, define the left and right multiplication operators $L_a, R_a:A\rightarrow A$ by
$L_a(b)=a\circ b$ and $R_a(b)=b\circ a$ for all $b\in A$.
For $n\ge 1$, denote by $A_n(X)$ the subspace of $A$ spanned by all monomials in $X$ of length not exceeding $n$.
The right-symmetric identity
$$
(a\circ b)\circ c-a\circ (b\circ c)=(a\circ c)\circ b-a\circ (c\circ b)
$$
gives
$$
L_{a\circ b}=L_aL_b+R_bL_a-L_aR_b
$$
and the left commutativity $c\circ (a \circ b)=a\circ (c \circ b) $ gives
$
R_{a \circ b}=L_aR_b.
$
By induction on the length, for every monomial $w$ in $X$ of length $d$, both $L_w$ and $R_w$ are linear
combinations of products $T_1T_2 \cdots T_d$ with $T_i\in \{L_z, R_z| z\in X\}$.
Now let $w=u\circ v$ be a monomial of length $d\ge 2$, where $u$ has length $k\ge 1$. Then $w=L_u(v)$ is a linear combination of elements
$T_1T_2 \cdots T_k(v)$.
Each $T_2 \cdots T_k(v)$ is a linear combination of monomials of length $d-1$.
Hence $w\in X\circ A_{d-1}(X)+A_{d-1}(X)\circ X$.
Since $\GK(A)<1$, there exists some $n$ such that $A_n(X)=A_{n+1}(X)$.
Then
$$
A_{n+2}(X)=A_{n+1}(X)+X\circ A_{n+1}(X)+A_{n+1}(X)\circ X=A_{n+1}(X),
$$
and inductively $A_m(X)=A_n(X)$ for all $m\geq n$.
Therefore,
$A = A_n(X)$ is finite-dimensional and thus $\GK(A)=0$.
\end{proof}

\begin{corollary}

  \begin{enumerate}[(1)]
    \item Let $A$ be a finitely generated Novikov algebra.
    Then $A$ is finite-dimensional if and only if $\GK(A)=0$.
    \item Let $A$ be a finitely generated simple Novikov algebra with $\GK(A)<1$
    over an algebraically closed field of characteristic zero.
    Then $A$ is one-dimensional.
  \end{enumerate}
\end{corollary}
\begin{proof}
  (1) It follows immediately from the proof of Theorem \ref{thm-gap01}.

  (2) Since $\GK(A)<1$, it follows from Theorem \ref{thm-gap01} and part (1) of the corollary that $A$ is finite-dimensional.
  Now the statement follows from a result of Zelmanov \cite{Zelmanov} stating that every finite-dimensional simple Novikov algebra over an algebraically closed field of characteristic zero is one-dimensional.
\end{proof}

\section{The free Novikov algebra on one generator and Novikov algebras of integral GK-dimension}
\label{sec_GK-int}
In this section we first study the free Novikov algebra on one generator and then
construct a one-generated Novikov algebra $A$ with $\GK(A)=m$, where $m$ is an arbitrary positive integer.

Let $x^1=x$ and $x^{\alpha+1}=x^{\alpha}\circ x$ for $\alpha\in\NN^*$.
Let
\begin{align*}
  B_0:=&\{x\},\\
  B_1:=&\{x^{\alpha_1+1} \mid \alpha_1 \in \NN^*\},\\
  B_2:=&\{x^{\alpha_2} \circ x^{\alpha_1+1} \mid \alpha_1,\alpha_2\in \NN^* \mbox{ and } \alpha_2\le \alpha_1 \},\\
\cdots&\\
  B_{s}:=&\{x^{\alpha_s} \circ (\dots(x^{\alpha_2} \circ x^{\alpha_1+1})\dots)
\mid \alpha_i\in \NN^*  \mbox{ and } \alpha_s\le \dots \le \alpha_2 \le \alpha_1\}\\
\cdots&
\end{align*}
and
\[
B:=\bigcup_{i=0}^{\infty}B_i.
\]
\begin{proposition}[{\cite{DL02}}]\label{prop1}
Let $(\mathcal{N}(x),\ \circ )$ be the free Novikov algebra generated by $x$ and let $B$ be the set defined as above.
Then $B$ forms an $\FF$-basis of $(\mathcal{N}(x),\ \circ )$.
\end{proposition}

For each word $w\in B$, let $\dd(w)$ denote the degree (or length) of $w$
(i.e., the number of occurrences of $x$ in $w$).
Let $s$ be a positive integer. We define an order on $B_s$ as follows:
let $u=x^{\alpha_s}\circ(\dots(x^{\alpha_2}\circ x^{\alpha_1+1})\dots), v=x^{\beta_s}\circ(\dots(x^{\beta_2}\circ x^{\beta_1+1})\dots)\in B_s$, then
$u>v$ if
\begin{enumerate}
\item[(i)]  \ $\dd(u)>\dd(v)$, or
\item[(ii)]\ $\dd(u)=\dd(v)$ and $(\alpha_1,\dots,\alpha_s)>(\beta_1,\dots,\beta_s)$ lexicographically.
\end{enumerate}

Now let us define an order on $B$ as follows
$$
B_0<B_1<\dots <B_s<\dots.
$$
Clearly, this is a well order on $B$ and unless otherwise stated, it is used throughout this section.
For each non-zero element $f\in \mathcal{N}(x)$,
written as a linear combination of elements of $B$,
let $\bar f$ denote its leading word with respect to this order and $\lc(f)$ its leading coefficient.

For any $\alpha_1,\dots,\alpha_s \in \NN^* $, denote by $[x^{\alpha_s}, \dots, x^{\alpha_2},x^{\alpha_1};x]$ the non-associative word
 $x^{\beta_s} \circ (\dots(x^{\beta_2} \circ x^{\beta_1+1})\dots)$, where
 $\beta_1, \dots, \beta_s $ is a permutation of  $\alpha_1, \dots, \alpha_s $ such that $\beta_s \le  \dots \le \beta_1 $.
 Since $x^{\gamma_1+1} = x^{\gamma_1} \circ x$ and $a \circ (b \circ c) = b \circ (a \circ c)$ for all $a, b, c $ (left commutativity), the element $x^{\gamma_s} \circ (\dots (x^{\gamma_2} \circ x^{\gamma_1+1}) \dots)$ of $\mathcal{N}(x)$ does not depend on the order of $\gamma_1, \dots, \gamma_s \in \mathbb{N}^*$; in particular, it equals $[x^{\gamma_s}, \dots, x^{\gamma_1}; x]$. This is used repeatedly below.

\begin{lemma}\label{l1}
Let $u=x^{\alpha_s}\circ(\dots(x^{\alpha_2}\circ x^{\alpha_1+1})\dots), v=x^{\beta_t}\circ(\dots(x^{\beta_2}\circ x^{\beta_1+1})\dots)\in \bigcup_{i=1}^{\infty}B_i$. Then in $(\mathcal{N}(x),\ \circ )$ the following statements hold.
\begin{enumerate}
\item[(1)]  $u \circ x=\sum_{i=1}^s[x^{\alpha_s}, \dots, x^{\alpha_i+1},\dots, x^{\alpha_1};x]-(s-1)[x,x^{\alpha_s}, \dots, x^{\alpha_1};x]$.
\item[(2)] $u \circ v=\sum_{i=1}^s[x^{\alpha_s}, \dots, x^{\alpha_i+1},\dots, x^{\alpha_1},x^{\beta_t}, \dots, x^{\beta_1};x]\\
    -(s-1)[x,x^{\alpha_s}, \dots, x^{\alpha_1},x^{\beta_t}, \dots, x^{\beta_1};x]$.
\end{enumerate}
\end{lemma}
\begin{proof} (1)
The statement clearly holds for $s=1$. Let us assume that $s\ge2$. Then, by the Novikov
identities and induction on $s$,
\begin{align*}
u \circ x=&(x^{\alpha_s}\circ(\dots(x^{\alpha_2}\circ x^{\alpha_1+1})\dots)) \circ x\\
=&(x^{\alpha_s} \circ x)\circ (x^{\alpha_{s-1}}\circ(\dots(x^{\alpha_2}\circ x^{\alpha_1+1})\dots))\\
-&x^{\alpha_s} \circ (x\circ (x^{\alpha_{s-1}}\circ(\dots(x^{\alpha_2}\circ x^{\alpha_1+1})\dots)))\\
+&x^{\alpha_s} \circ ((x^{\alpha_{s-1}}\circ(\dots(x^{\alpha_2}\circ x^{\alpha_1+1})\dots))\circ x)\\
=&[x^{{\alpha_s}+1},x^{\alpha_{s-1}},\dots, x^{\alpha_1};x]
-[x^{\alpha_s}, x, x^{\alpha_{s-1}},\dots,x^{\alpha_1};x]\\
+&x^{\alpha_s}\circ (\sum_{i=1}^{s-1}[x^{\alpha_{s-1}}, \dots, x^{\alpha_i+1},\dots, x^{\alpha_1};x]-(s-2)[x,x^{\alpha_{s-1}}, \dots, x^{\alpha_1};x])\\
=&[x^{{\alpha_s}+1},x^{\alpha_{s-1}},\dots, x^{\alpha_1};x]
-[x,x^{\alpha_s}, x^{\alpha_{s-1}},\dots,x^{\alpha_1};x]\\
+&\sum_{i=1}^{s-1}[x^{\alpha_s},x^{\alpha_{s-1}}, \dots, x^{\alpha_i+1},\dots, x^{\alpha_1};x]-(s-2)[x,x^{\alpha_s}, x^{\alpha_{s-1}}, \dots, x^{\alpha_1};x]\\
=&\sum_{i=1}^s[x^{\alpha_s}, \dots, x^{\alpha_i+1},\dots, x^{\alpha_1};x]-(s-1)[x,x^{\alpha_s}, \dots, x^{\alpha_1};x].
\end{align*}

(2) If $t=1$, then
$u \circ v=u\circ (x^{\beta_1}\circ x)=x^{\beta_1} \circ (u\circ x)$ and by part (1)
\begin{align*}
u \circ v=&x^{\beta_1} \circ (\sum_{i=1}^s[x^{\alpha_s}, \dots, x^{\alpha_i+1},\dots, x^{\alpha_1};x]-(s-1)[x,x^{\alpha_s}, \dots, x^{\alpha_1};x])\\
=&\sum_{i=1}^s[x^{\alpha_s}, \dots, x^{\alpha_i+1},\dots, x^{\alpha_1},x^{\beta_1};x]-(s-1)[x,x^{\alpha_s}, \dots, x^{\alpha_1},x^{\beta_1};x].
\end{align*}
Hence the statement holds for the case $t=1$. Now let us assume that $t\ge 2$.
By the inductive hypothesis
\begin{align*}
u \circ v=&x^{\beta_t} \circ (u\circ (x^{\beta_{t-1}}\circ(\dots(x^{\beta_2}\circ x^{\beta_1+1})\dots)))\\
=&x^{\beta_t} \circ (\sum_{i=1}^s[x^{\alpha_s}, \dots, x^{\alpha_i+1},\dots, x^{\alpha_1},x^{\beta_{t-1}}, \dots, x^{\beta_1};x]\\
-&(s-1)[x,x^{\alpha_s}, \dots, x^{\alpha_1},x^{\beta_{t-1}}, \dots, x^{\beta_1};x])\\
=&\sum_{i=1}^s[x^{\alpha_s}, \dots, x^{\alpha_i+1},\dots, x^{\alpha_1},x^{\beta_t}, \dots, x^{\beta_1};x]\\
    -&(s-1)[x,x^{\alpha_s}, \dots, x^{\alpha_1},x^{\beta_t}, \dots, x^{\beta_1};x].
\end{align*}
Therefore the statements are proved.
\end{proof}
\begin{corollary}\label{c1}
Let $u\in B_s, s\ge 0$ and $v\in B_t, t\ge 0$. Then in $(\mathcal{N}(x),\ \circ )$
$$
u \circ v\in \FF (B_{s+t}\cup B_{s+t+1}),
$$
where $\FF (B_{s+t}\cup B_{s+t+1})$ is the $\FF$-vector space spanned by the set $B_{s+t}\cup B_{s+t+1}$.
\end{corollary}
\begin{proof}
If $u\in B_0$ (equivalently $u=x$) and $v\in B_t$, then obviously $u\circ v \in B_{1+t}$. In the other cases, the statement follows from Lemma \ref{l1}.
\end{proof}

Now let us fix a positive integer $m$, and let $B_{\le m}:=\bigcup_{0\le i\le m} B_i$,  $B_{< m}:=\bigcup_{0\le i<m} B_i$ and $B_{>m}:=\bigcup_{i>m} B_i$.
Let $\FF B_{>m}$ be the $\FF$-vector space generated by $B_{>m}$.
\begin{corollary}\label{c2}
$\FF B_{>m}$ is an ideal of $(\mathcal{N}(x),\ \circ )$.
\end{corollary}
\begin{proof}
The statement follows immediately from Corollary \ref{c1}.
\end{proof}

Let $\mathcal{A}(x;m)$ denote the Novikov algebra $\mathcal{N}(x)/\FF B_{>m}$, where $\mathcal{N}(x)$ is the free Novikov algebra generated by $x$ and $\FF B_{>m}$ is defined as above.
Then we have the following corollary.
\begin{corollary}\label{c3}
The set $B_{\le m}$ forms  a linear basis of  $\mathcal{A}(x;m)$.
\end{corollary}

\begin{lemma}\label{l2}
Let $u\in B_m$ and $v\in B_{\le m}$. Then in $\mathcal{A}(x;m)$
\begin{enumerate}
\item[(1)] $v\circ u=0$.
\item[(2)] $u\circ x\in \FF B_m $.
\item[(3)] $u\circ v=0$ if $v\ne x$.
\end{enumerate}
\end{lemma}
\begin{proof}
Part (1). If $v=x$, then $v\circ u\in B_{m+1}$ and thus $v\circ u=0$ in $\mathcal{A}(x;m)$.
For the case $v\ne x$, it follows from Corollary \ref{c1}.

Part (2) and Part (3) follow directly from Lemma \ref{l1}.
\end{proof}

\begin{lemma}\label{l3}
Let $u=x^{\alpha_m} \circ (\dots(x^{\alpha_2} \circ x^{\alpha_1+1})\dots)\in B_m$ with $1\le \alpha_m\le \dots \le \alpha_2< \alpha_1$. Then in $\mathcal{A}(x;m)$
\begin{enumerate}
\item[(1)] $\overline{u\circ x}=x^{\alpha_m} \circ (\dots(x^{\alpha_2} \circ x^{\alpha_1+2})\dots)$.
\item[(2)] $\lc{(u\circ x)}=1$.
\end{enumerate}
\end{lemma}
\begin{proof}
By Lemma \ref{l1}(1), in $\mathcal{A}(x;m)$ the element $u \circ x$ is the sum of the words $[x^{\alpha_m}, \dots, x^{\alpha_i+1}, \dots, x^{\alpha_1}; x]$, $1 \le i \le m$, all of degree $\mathrm{d}(u)+1$. Since $\alpha_i+1 \le \alpha_1$ for $2 \le i \le m$, the word obtained for $i=1$, namely $x^{\alpha_m} \circ (\dots(x^{\alpha_2} \circ x^{\alpha_1+2})\dots)$, is strictly larger than, and different from, the words obtained for $i \ge 2$. This proves (1) and (2).
\end{proof}

In order to study the GK-dimension of $\mathcal{A}(x;m)$,
we first prove the following lemma.
Suppose $n\in\NN^*$. Let
\begin{align*}
  \#
  \begin{cases}
    z_1+\dots+z_l=n\\
    z_1\leq z_2\leq\dots\leq z_l
  \end{cases}
\end{align*}
denote the number of solutions in positive integers $z_1,\dots, z_l$ of the system
\begin{align*}
  \begin{cases}
    z_1+\dots+z_l=n\\
    z_1\leq z_2\leq\dots\leq z_l
  \end{cases}.
\end{align*}

In the sequel, we shall use the notation $``cn^t+\LDT"$ to mean $cn^t+o(n^t)$, where $ c,t\in \RR^+$  and $o(n^t)$ is a  sum of lower degree terms of the form~$c_sn^{s}$ with $0\le s<t$ and $c_s\in \RR$.  Since the terms in $\LDT$ do not affect the growth of $cn^t+\LDT$, we will identify $c(n^t+\LDT)$ with $cn^t+\LDT$ for convenience.

\begin{lemma}
  \label{lemma_NofS}
  Suppose $l,n\in\NN^*$.
  Let \begin{align*}
  f_l(n):=\#
  \begin{cases}
    z_1+\dots+z_l=n\\
    z_1\leq z_2\leq\dots\leq z_l
  \end{cases}.
\end{align*}
  Then
\[
\frac1{l!}\left(\frac1{(l-1)!}n^{l-1}+\LDT\right)\leq  f_l(n) \leq \frac1{(l-1)!}n^{l-1}+\LDT
\]
  where LDT stands for a  sum of terms of degree (of $n$) less than $l-1$.
    As a consequence,
  $f_l(n)\sim n^{l-1}$.
\end{lemma}
\begin{proof}
Define a map $f$ from
\begin{align*}
  D_1:=\{(\beta_1,\dots,\beta_l)\in {\NN^*}^{l}\mid \beta_1+\dots+\beta_l=n\}
\end{align*}
to
\begin{align*}
  D_2:=\{(\beta_1,\dots,\beta_l)\in {\NN^*}^{l}\mid \beta_1+\dots+\beta_l=n, \beta_1\leq \beta_2\leq \dots\leq \beta_l\}
\end{align*}
by
\begin{align*}
  f(\beta_1,\dots,\beta_l)=
  (\gamma_1,\dots,\gamma_l)
\end{align*}
where $\gamma_1,\dots,\gamma_l$ is a permutation of $\beta_1,\dots,\beta_l$ and
$\gamma_1\leq \gamma_2\leq\dots\leq\gamma_l$.
It is easy to see that $f$ is onto, and each element in $D_2$ has at most $l!$ preimages in $D_1$.
Thus
$\frac1{l!} |D_1|\leq |D_2|\leq |D_1|$.
It is well known that $|D_1|={n-1\choose l-1}=\frac1{(l-1)!}n^{l-1}+\LDT$,
where LDT stands for lower degree terms.
As a result,
\[
\frac1{l!}\left(\frac1{(l-1)!}n^{l-1}+\LDT\right)\leq |D_2|\leq \frac1{(l-1)!}n^{l-1}+\LDT
\]
and hence $f_l(n)=|D_2|\sim n^{l-1}$.
\end{proof}

\begin{proposition}\label{prop_3}
  \label{prop_GK-P}
  $\GK( \mathcal{A}(x;m) )=m$.
\end{proposition}
\begin{proof}
Let $g(n)$ denote the number of elements in $B_{\le m}$ of degree $n$, and $g_i(n)$ the number of elements in $B_i$ of degree $n$, where $1\le i\le m$.
For $n\ge 2$, we have $g_i(n) = f_i(n-1)$, so
by Lemma \ref{lemma_NofS},
$$
g(n)=1+g_1(n)+g_2(n)+g_3(n)+\dots+g_{m}(n)\sim n^{m-1}.
$$
Therefore,
\[
\GK(\mathcal{A}(x;m))
=\limsup_{n\to\infty}\log_n\sum_{i=1}^ng(i)=m,
\]
as desired.
\end{proof}
\begin{corollary}\label{GK=infty}
 $\GK(\mathcal{N}(x))=\infty$.
\end{corollary}
\begin{proof}
Since $\mathcal{A}(x;m)$ is a quotient of $\mathcal{N}(x)$, we have $\GK(\mathcal{N}(x))\geq  m$ for every positive integer $m$. 
Thus $\GK(\mathcal{N}(x))=\infty$.
\end{proof}

\section{Novikov algebras of non-integral GK-dimension }
\label{sec_GK-nonInt}
In this section, we construct,
for an arbitrary real number $r>1$,
a one-generated Novikov algebra $A$ such that $\GK(A)=r$.

For a given integer $m>1$,
fix a real number $\theta$ with
$\frac{m-2}{m-1}<\theta<1$ and an integer $N=N(m,\theta)\ge 1$ such that the function $\frac{n-1}{m}-n^{\theta}$ in $n$ is increasing for $n\ge N$. For
each $n\ge N$, let
\begin{align*}
T_n:=\{x^{\alpha_m} \circ (\dots(x^{\alpha_2} \circ x^{\alpha_1+1})&\dots)\mid 1\le \alpha_m\le \dots \le \alpha_2< \alpha_1,\sum_{i=1}^m\alpha_i=n-1,\\
&1\le \alpha_m \leq \frac{n-1}m-n^{\theta}\},
\end{align*}
and
$$
T=T(m,\theta):=\cup_{n\ge N} T_n.
$$

Let $V_{m-1}:=\{(\alpha_m,\dots, \alpha_2)\mid \alpha_i\in \NN^*, 2\le i \le m \ \mbox {and}  \ \alpha_m\le \dots \le \alpha_2 \}$.
For each ${\bf {b}}=(\alpha_m,\dots, \alpha_2)\in V_{m-1}$, denote
\[
B_{m}({\bf {b}}):=\{x^{\alpha_m} \circ (\dots(x^{\alpha_2} \circ x^{\alpha_1+1})\dots)\in B_{m}\mid {\bf {b}}=(\alpha_m,\dots,\alpha_2),\alpha_1\in\NN^*\}.
 \]
It is clear that $\cup_{{\bf {b}}\in V_{m-1}}B_{m}({\bf {b}})=B_{m}.$
Define a map
\[
\psi:B_{m}\longrightarrow \NN^*,\ x^{\alpha_m} \circ (\dots(x^{\alpha_2} \circ x^{\alpha_1+1})\dots) \mapsto \alpha_1.
\]
Note that $T\cap B_{m}({\bf {b}})\ne \varnothing$ for all ${\bf {b}}\in V_{m-1}$,
since $\frac{n-1}m-n^{\theta}\to \infty$ as $n\to\infty$.

Now for each ${\bf {b}}\in V_{m-1}$,
let us choose the word $u_{\mathbf{b}} \in T \cap B_m(\mathbf{b})$ such that $\psi(u_{\mathbf{b}}) \le \psi(w)$ for all $w \in T \cap B_m(\mathbf{b})$. Since the function $\frac{n-1}{m} - n^{\theta}$ is increasing for $n \ge N$, we have
\begin{equation}
T \cap B_m(\mathbf{b}) = \{w \in B_m(\mathbf{b}) \mid \psi(w) \ge \psi(u_{\mathbf{b}})\} \quad \text{for every } \mathbf{b} \in V_{m-1}.
\end{equation}

\begin{lemma}\label{l4}
\label{xxl2.5}
Let $I$ be the ideal of $\mathcal{A}(x;m)$ generated by $\{u_{\bf b}\mid {\bf {b}}\in V_{m-1}\}$.
Let $R_x:\mathcal{A}(x;m)\rightarrow \mathcal{A}(x;m)$ be the linear map defined by $R_x(f)=f\circ x$.
Then $\{R_x^t(u_{\bf b})\mid {\bf {b}}\in V_{m-1},  t\in \NN\}$ forms a linear basis of $I$.
\end{lemma}
\begin{proof}
By Lemma \ref{l2}, $\mathbb{F}B_m$ is an ideal of $\mathcal{A}(x;m)$, and a subspace of $\mathbb{F}B_m$ is an ideal if and only if it is stable under $R_x$. Hence $I$ is linearly spanned by $\{R_x^t(u_{\mathbf{b}}) \mid \mathbf{b} \in V_{m-1}, t \in \mathbb{N}\}$. By Lemma \ref{l1}(1), for every word $w \in B_m$, all words occurring in $w \circ x$ are less than or equal to the word obtained from $w$ by replacing $\alpha_1$ with $\alpha_1 + 1$. Consequently, if $w < w'$ are words in $B_m$ of the same degree and $w'$ satisfies $\alpha_2 < \alpha_1$, then all words occurring in $w \circ x$ are smaller than $\overline{w' \circ x}$ (see Lemma \ref{l3}). Let $\mathbf{b} = (\alpha_m, \dots, \alpha_2) \in V_{m-1}$. By Lemma \ref{l3} and induction on $t$, we obtain
\[
 \overline{R_x^t(u_{\mathbf{b}})} = x^{\alpha_m} \circ (\dots (x^{\alpha_2} \circ x^{\psi(u_{\mathbf{b}})+t+1}) \dots) \quad \text{and} \quad \mathrm{lc}(R_x^t(u_{\mathbf{b}})) = 1.
\]
In particular, the elements $R_x^t(u_{\mathbf{b}})$, $\mathbf{b} \in V_{m-1}$, $t \in \mathbb{N}$, have pairwise distinct leading words, and thus they are linearly independent. The statement is proved.
\end{proof}

From Lemma \ref{l4} and its proof, it follows immediately that
\begin{corollary}
\label{c4}
The set $B_{\le m} \setminus \{\overline{R_x^t(u_{\mathbf{b}})} \mid \mathbf{b} \in V_{m-1}, t \in \mathbb{N}\}=B_{\le m} \setminus T$ forms a linear basis of $\mathcal{A}(x;m)/I$.
\end{corollary}

Faulhaber's formula (stated in general form by Jakob Bernoulli in \textit{Ars Conjectandi}, 1713) expresses the sum $1^k + 2^k + \cdots + n^k$, $k \in \mathbb{N}$, as a polynomial in $n$ with highest term $\frac{n^{k+1}}{k+1}$. More generally, we have that
\[
\sum_{i=1}^n i^a \sim n^{a+1} \quad \text{for every real number } a \ge 0.
\]
These facts will be used in the proof of the following lemma.

\begin{lemma}\label{l7}
\label{xxl2.6}
Let $m\geq 2$ be an integer and $\theta$ be a real number satisfying
$\frac{m-2}{m-1} <\theta <1$.
Let $I$ be the ideal of $\mathcal{A}(x;m)$ generated by $\{u_{\bf b}\mid {\bf {b}}\in V_{m-1}\}$.
Then
$$\GK(\mathcal{A}(x;m)/I)=1+(m-1)\theta.$$
\end{lemma}

\begin{proof}
Let $C_n$ be the set of all words of $B_{\le m} \setminus T$ of degree $n$ and
$C_n^{(1)}$ be the set of all words of $B_{<m}$ of degree $n$. Let
$$
C_n^{(2)}=\{x^{\alpha_m} \circ (\dots(x^{\alpha_2} \circ x^{\alpha_1+1})\dots)\mid \alpha_m\le \dots \le \alpha_2=\alpha_1,\sum_{i=1}^m\alpha_i=n-1\}
$$
and
\begin{align*}
C_n^{(3)}=\{x^{\alpha_m} \circ (\dots (x^{\alpha_2} \circ x^{\alpha_1+1})&\dots)\mid \alpha_m\le \dots \le \alpha_2<\alpha_1,\sum_{i=1}^m\alpha_i=n-1,\\
&\frac{n-1}{m}-n^{\theta} < \alpha_m < \frac{n-1}{m} \}.
\end{align*}
For $n \ge N$, a word of $B_m$ of degree $n$ lies in $T$ if and only if it lies in $T_n$, and $\alpha_m < \frac{n-1}{m}$ whenever $\alpha_2 < \alpha_1$. Hence $C_n$ is the disjoint union $C_n = C_n^{(1)} \sqcup C_n^{(2)} \sqcup C_n^{(3)}$ for $n \ge N$.

Let $f(n), g(n)$ and $h{(n)}$ denote the cardinalities of $C_n^{(1)}$, $C_n^{(2)}$ and $C_n^{(3)}$ respectively.  Then
  \begin{align*}
   h{(n)}=&\#
    \begin{cases}
      \alpha_m+\dots+\alpha_2+\alpha_1=n-1,\\
    \alpha_m\le \dots \le \alpha_2 <\alpha_1,\\
    \frac{n-1}m- n^{\theta}<\alpha_m< \frac{n-1}m.\\
    \end{cases}\\
     =&\#
    \begin{cases}
      \beta_m+\dots+\beta_2+\beta_1=n-2,\\
    \beta_m\le \dots \le \beta_2 \le \beta_1,\\
    \lfloor \frac{n-1}m- n^{\theta}+1\rfloor \le \beta_m\le
    \lceil \frac{n-1}m-1\rceil,
    \end{cases}
  \end{align*}
where $\beta_1=\alpha_1-1$ and $\beta_i=\alpha_i$
for $2\leq i\leq m$.

 Note that, for a fixed $\beta_m$, letting
 $\gamma_i=\beta_i-\beta_m+1$ for $1\leq i\leq m-1$,
 we have that
  \begin{align*}
    &\#\begin{cases}
    \beta_m+\dots+\beta_2+\beta_1=n-2,\\
    \beta_m\le \dots \le \beta_2 \le \beta_1,
    \end{cases} \\
    =&\#\begin{cases}
      \gamma_{m-1}+\dots+\gamma_2+\gamma_1=n-2-\beta_m-(m-1)(\beta_m-1),\\
      \gamma_{m-1}\le \dots \le \gamma_2 \le \gamma_1,
    \end{cases}\\
    =&\#\begin{cases}
      \gamma_{m-1}+\dots+\gamma_2+\gamma_1=n-m\beta_m+m-3,\\
      \gamma_{m-1}\le \dots \le \gamma_2 \le \gamma_1.
    \end{cases}
  \end{align*}

Let $a=\lfloor\frac{n-1}m- n^{\theta}+1\rfloor$,
$b=\lceil \frac{n-1}m-1\rceil$ and
\begin{align*}
    h_i(n)=\#
    \begin{cases}
      \gamma_{m-1}+\dots+\gamma_2+\gamma_1=n-mi+m-3,\\
    \gamma_{m-1}\leq\dots\leq \gamma_2\le \gamma_1,
    \end{cases}
  \end{align*}
  for $a\leq i\leq b$.
  Then $h{(n)}=h_a{(n)}+h_{a+1}{(n)}+\dots+h_b{(n)}$.

Since $\frac{n-1}m- n^{\theta}<a\leq \frac{n-1}m- n^{\theta}+1$,
we have
\[
mn^{\theta}-2\leq n-ma+m-3<mn^{\theta}+m-2.
\]
Thus it follows from Lemma \ref{lemma_NofS} that
\begin{align*}
 h_a{(n)}&=f_{m-1}(n-ma+m-3)\\
 &\geq \frac1{(m-1)!}\left(\frac1{(m-2)!}
 (n-ma+m-3)^{m-2}+\LDT\right)
 \\
 &\geq \frac{(mn^{\theta}-2)^{m-2}}{(m-1)!(m-2)!}+\LDT
 \end{align*}
and
\begin{align*}
 h_a{(n)}\leq \frac{(n-ma+m-3)^{m-2}}{(m-2)!}+\LDT
 < \frac{(mn^{\theta}+m-2)^{m-2}}{(m-2)!}+\LDT.
\end{align*}
For $a\leq i\leq b$,
we have $n-mi+m-3=n-ma+m-3-(i-a)m$ and thus
$$
mn^{\theta}-(i-a)m-2\leq n-mi+m-3
<mn^{\theta}-(i-a-1)m-2.
$$
Hence, similarly as for $h_a(n)$, we have more generally that
\begin{align*}
 \frac{(mn^{\theta}-(i-a)m-2)^{m-2}}{(m-1)!(m-2)!}+\LDT
 &\leq  h_i{(n)}\\
  &< \frac{(mn^{\theta}-(i-a-1)m-2)^{m-2}}{(m-2)!}+\LDT.
 \end{align*}
Note that
$
\lfloor n^{\theta}\rfloor-2 < b-a+1< \lfloor n^{\theta}\rfloor+2.
$
Thus we obtain that, for $n\gg 0$,
\begin{align*}
h(n) &\ge \sum_{i=a}^{a+\lfloor n^{\theta} \rfloor-3} h_i(n) \qquad (\text{as } h_i(n) \ge 0 \text{ and } a + \lfloor n^{\theta} \rfloor - 3 \le b) \\
&\ge \sum_{i=a}^{a+\lfloor n^{\theta} \rfloor-3} \left( \frac{(mn^{\theta} - (i-a)m - 2)^{m-2}}{(m-1)!(m-2)!} + \text{LDT} \right) \\
&= \frac{m^{m-2}}{(m-1)!(m-2)!} \sum_{j=1}^{\lfloor n^{\theta} \rfloor-2} \left( \left(n^{\theta} - (j-1) - \frac{2}{m}\right)^{m-2} + \text{LDT} \right) \qquad (j := i - a + 1) \\
&\ge \frac{m^{m-2}}{(m-1)!(m-2)!} \sum_{j=1}^{\lfloor n^{\theta} \rfloor-2} \left( (\lfloor n^{\theta} \rfloor - j)^{m-2} + \text{LDT} \right) \\
&= \frac{m^{m-2}}{(m-1)!(m-2)!} \sum_{k=2}^{\lfloor n^{\theta} \rfloor-1} \left( k^{m-2} + \text{LDT} \right) \qquad (k := \lfloor n^{\theta} \rfloor - j) \\
&=\frac{m^{m-2}}{(m-1)!(m-2)!(m-1)}
\left( \lfloor n^{\theta}\rfloor-1\right)^{m-1}+\LDT\\
&\geq \frac{m^{m-2}}{(m-1)!(m-1)!}
\left( n^{\theta}-2\right)^{m-1}+\LDT\\
&\geq \frac{m^{m-2}}{(m-1)!(m-1)!}
 n^{(m-1)\theta}+\LDT
\end{align*}
and that
\begin{align*}
  h{(n)}
 &< \sum_{i=a}^b \frac{(mn^{\theta}-(i-a-1)m-2)^{m-2}}{(m-2)!}+\LDT\\
 &< \frac{m^{m-2}}{(m-2)!}\sum_{i=a}^b(n^{\theta}-(i-a-1))^{m-2}+\LDT\\
 & = \frac{m^{m-2}}{(m-2)!}\sum_{j=1}^{b-a+1}(n^{\theta}-j+2)^{m-2}+\LDT
 \ \ \ (j:=i-a+1)
 \\
 & <
 \frac{m^{m-2}}{(m-2)!}\sum_{j=1}^{\lfloor n^{\theta}\rfloor+2}
 (\lfloor n^{\theta}\rfloor-j+3)^{m-2}+\LDT\\
 & =
  \frac{m^{m-2}}{(m-2)!}\sum_{k=1}^{\lfloor n^{\theta}\rfloor+2}
 k^{m-2}+\LDT\\
 & \leq \frac{m^{m-2}}{(m-2)!(m-1)}
 \left(\lfloor n^{\theta}\rfloor+2\right)^{m-1}+\LDT\\
 & \leq \frac{m^{m-2}}{(m-2)!(m-1)}
 \left( n^{\theta}+2\right)^{m-1}+\LDT\\
& \leq \frac{m^{m-2}}{(m-1)!}
  n^{(m-1)\theta}+\LDT.
 \end{align*}
Hence
\begin{align*}
 d_n&:=h(1)+h(2)+\dots+h(n)\geq \frac{m^{m-2}}{(m-1)!(m-1)!}\sum_{i=1}^n
 i^{(m-1)\theta}+\LDT \\
 &\sim n^{1+(m-1)\theta}
\end{align*}
and
\begin{align*}
 d_n&\leq \frac{m^{m-2}}{(m-1)!}\sum_{i=1}^n
  i^{(m-1)\theta}+\LDT \sim n^{1+(m-1)\theta}.
\end{align*}
Therefore,
$d_n\sim n^{1+(m-1)\theta}$.

As in the proof of Proposition \ref{prop_3}, it is easy to verify that
$\sum_{i=1}^n f(i)+\sum_{i=1}^ng(i)\sim n^{m-1}$.

Since $\frac{m-2}{m-1} < \theta$, we have that $1 + (m-1)\theta > m-1$. Since $\sum_{i=1}^n |C_i|$ and $\sum_{i=1}^n (f(i) + g(i)) + d_n$ differ by a constant, Corollary \ref{c4} gives
\[
\GK(\mathcal{A}(x; m)/I) = \limsup_{n \to \infty} \log_n \sum_{i=1}^n |C_i| = 1 + (m-1)\theta,
\]
as desired.
\end{proof}

\begin{theorem}
\label{thm-02}
Let $q\ge 1$ be a real number. Then there exists a one-generated (right) Novikov algebra $A$ such that $\GK(A)=q$.
\end{theorem}
\begin{proof}
If $q$ is an integer, the statement follows from Proposition \ref{prop_3} with $m = q$. Otherwise, let $m = \lceil q \rceil \ge 2$ and $\theta = \frac{q-1}{m-1}$. Then $\frac{m-2}{m-1} < \theta < 1$ and $1 + (m-1)\theta = q$, so the statement follows from Lemma \ref{l7}.
\end{proof}
As a consequence of Theorem~\ref{thm-02},  Bergman's gap theorem fails for Novikov
algebras. This places Novikov algebras with Lie algebras, Jordan superalgebras and brace
algebras, rather than with associative algebras, Jordan algebras and dialgebras.

\section*{Acknowledgments}
Y. Li was
partially supported by the Special Projects for Key Fields of the Education Department of Guangdong Province (No. 2026ZDZX1028).
Y.-J. Xu was partially
supported by Shandong Provincial Natural Science Foundation (No. ZR2024MA052). J.J. Zhang was partially
supported by the US National Science Foundation (Nos. DMS-2001015 and DMS-2302087). Z.-R. Zhang was supported by the
Guangdong Basic and Applied Basic Research Foundation (No. 2024A1515013122).
X.-G. Zhao was partially supported by
the Guangdong Basic and Applied Basic Research Foundation (No. 2023A1515011690)
and the Characteristic Innovation Project of Guangdong Provincial Department of Education (No. 2025KTSCX145).


\end{document}